\documentclass{article}
\usepackage{amsmath,amssymb,amsthm}
\theoremstyle{definition}
\newtheorem{definition}{Definition}
\theoremstyle{plain}
\newtheorem{theorem}[definition]{Theorem}
\newtheorem{remark}[definition]{Remark}
\newtheorem{claim}[definition]{Claim}

\title{A Polarized Erd\H{o}s-Rado theorem}
\author{Jing Zhang}
\date{}

\begin{document}
\maketitle
\begin{abstract}
We show that for any $c: \omega_2\times \omega_3\to \omega$, there are infinite $A\subseteq \omega_2$ and $B\subseteq \omega_3$ such that $c\restriction (A\times B)$ is constant.
\end{abstract}

We model our proof on that of Todor\v{c}evi\'c \cite[Lemma~3]{Tod},
whose argument gives the analogous result for $\omega_1\times\omega_2$
under Chang's conjecture. He uses one model with a countable trace on
$\omega_1$. We allow the countable traces on $\omega_2$ to grow
continuously, with suitable end-extensions existing at successor stages.
In particular, it answers \cite[Question~9.3.2]{TodWalks}.

\begin{definition}
For an uncountable cardinal $\kappa$, the \emph{end-extension filtration
principle} $\mathrm{EFP}_\kappa$ asserts that for every sufficiently large
regular $\theta$ and every $x\in H(\theta)$ there is a continuous
$\in$-increasing sequence $\langle M_i:i<\omega_1\rangle$ of countable
elementary submodels of $H(\theta)$ with $x,\kappa\in M_0$ such that
for each $i<\omega_1$ there is a countable $M_i^*\prec H(\theta)$ with
\[
 M_i\prec M_i^*\prec M_{i+1},\qquad
 M_i\cap\kappa=M_i^*\cap\kappa,\qquad
 M_i\cap\kappa^+\subsetneq M_i^*\cap\kappa^+.
\]
Only the unstarred sequence is required to be continuous and
$\in$-increasing. 
\end{definition}

\begin{theorem}
$\mathrm{EFP}_{\omega_2}$ implies
\begin{equation}\label{polarizerelation}
\binom{\omega_2}{\omega_3}\longrightarrow
\binom{\omega}{\omega}^{1,1}_{\omega}
\end{equation}
or even \begin{equation}\label{polarizerelation+1}
\binom{\omega_2}{\omega_3}\longrightarrow
\binom{\omega+1}{\omega}^{1,1}_{\omega}
\end{equation}
\end{theorem}
\begin{proof}
Fix $f:\omega_2\times\omega_3\to\omega$ and apply the hypothesis to get $\langle M_i\prec M_i^*\prec M_{i+1} \prec H(\theta): i\in \omega\rangle$ with $f\in M_0$, where $\theta$ is a sufficiently large regular cardinal. For each $\xi<\omega_1$ choose
$\beta_\xi\in(M_\xi^*\cap\omega_3)\setminus M_\xi$. Put
$M=\bigcup_{\xi<\omega_1}M_\xi$ and $\delta=\sup(M\cap\omega_2)<\omega_2$. Fix $n<\omega$ and a stationary set $S\subseteq\omega_1$
of nonzero limit ordinals such that $f(\delta,\beta_\xi)=n$ for all $\xi\in S$.

Start with $A_0=B_0=\varnothing$ and $S_0=S$. At stage $m<\omega$ we
have sets $A_m,B_m$ of size $m$ and a stationary $S_m\subseteq S$.
For every $\xi\in S_m$ we require $A_m\cup B_m\subseteq M_\xi$ and
$f$ to be constantly $n$ on
\[
 (A_m\cup\{\delta\})\times(B_m\cup\{\beta_\xi\}).
\]
For each $\xi\in S_m$, the ordinal $\delta$ witnesses in $H(\theta)$
the existence of an $\alpha<\omega_2$ above every member of $A_m$
such that $f(\alpha,b)=n$ for all $b\in B_m\cup\{\beta_\xi\}$.
The parameters belong to $M_\xi^*$. By elementarity choose such an
$\alpha_\xi$ in $M_\xi^*\cap\omega_2=M_\xi\cap\omega_2$.

By continuity, $\xi\mapsto\min\{j<\xi:\alpha_\xi\in M_j\}$ is
regressive on $S_m$. By Fodor's lemma and the countability of the
resulting fixed $M_j$, there are a stationary $U\subseteq S_m$ and
an $a_m$ such that $\alpha_\xi=a_m$ for all $\xi\in U$. Put
\[
 \eta=\min U,\qquad b_m=\beta_\eta,\qquad S_{m+1}=U\setminus(\eta+1).
\]
Let $A_{m+1}=A_m\cup\{a_m\}$ and $B_{m+1}=B_m\cup\{b_m\}$.
Since $B_m\subseteq M_\eta$ and $b_m\notin M_\eta$, we know $b_m\not \in B_m$.
Both new points belong to $M_{\eta+1}$. It is easy to check that $A_{m+1}, B_{m+1}$ and $S_{m+1}$ maintain the construction invariant.
This completes the induction. The unions give the desired rectangle.
We may even adjoin $\delta$ to the first union to obtain order type
$\omega+1$.
\end{proof}

\begin{theorem}
$\mathrm{EFP}_{\omega_2}$ holds in ZFC.
\end{theorem}
\begin{proof}
Fix a regular $\theta>\omega_3$ and $x\in H(\theta)$. Work in
$H(\chi)$, where $\chi=(2^\theta)^+$, so that $H(\theta)\in H(\chi)$.
Take a continuous increasing chain
$\vec W=\langle W_\eta:\eta<\omega_2\rangle$ of elementary submodels
of $H(\chi)$ of size $\aleph_1$ such that
\[
 \omega_1\subseteq W_0,\qquad x,\theta,H(\theta)\in W_0,\qquad
 W_\eta,\eta\in W_{\eta+1}.
\]
Let $W=\bigcup_{\eta<\omega_2}W_\eta$. Then $\omega_2\subseteq W$.
Fix $\beta^*\in\omega_3\setminus W$. Take a continuous increasing chain
$\langle N_\xi:\xi<\omega_1\rangle$ of countable elementary submodels
of $H(\chi)$ such that
\[
 x,\theta,H(\theta),\vec W,W,\beta^*\in N_0,\qquad
 N_\xi,\xi\in N_{\xi+1}.
\]
Put $N=\bigcup_{\xi<\omega_1}N_\xi$ and $M=N\cap W$. Since
$\omega_1\subseteq N$, $\delta=N\cap\omega_2$ is an ordinal.
We have $M=W_\delta\in W$. Indeed, for $\eta<\delta$ we have
$W_\eta\in N$, hence $W_\eta\subseteq N$ by its size. Conversely,
every member of $N\cap W$ belongs to some $W_\eta$ with
$\eta\in N\cap\omega_2$ by elementarity. Now use continuity and
$W_\delta\in W_{\delta+1}$. In particular, $M\prec H(\chi)$.

Let $Y=M\cap H(\theta)$ and $P_\xi=N_\xi\cap W\cap H(\theta)$.
\begin{claim}\label{club}
For club many $\xi<\omega_1$, $P_\xi\in M$.
\end{claim}
\begin{proof}[Proof of the claim]
Since $Y\in W$ and $|Y|=\aleph_1$, fix a bijection $e:\omega_1\to Y$
in $W$. The continuous filtrations $\langle P_\xi:\xi<\omega_1\rangle$
and $\langle e[\xi]:\xi<\omega_1\rangle$ of $Y$ agree on a club.
Indeed, choose for each term of either filtration a term of the other
containing it and take common limit closure points of the two index maps.
At such $\xi$, $P_\xi=e[\xi]\in W$. Also $P_\xi\in N$, since
$N_\xi,W,H(\theta)\in N$.
\end{proof}

We have $W\cap H(\theta)\prec H(\theta)$ and $W\cap H(\theta)\in N_\xi$.
Thus $P_\xi\prec W\cap H(\theta)$ by the Tarski--Vaught test.
Since $Q_\xi=N_\xi\cap H(\theta)\prec H(\theta)$, we get
$P_\xi\prec Q_\xi$. Moreover, $P_\xi\cap\omega_2=Q_\xi\cap\omega_2$
as $\omega_2\subseteq W$, and $\beta^*\in(Q_\xi\cap\omega_3)\setminus P_\xi$.

Fix a club $C$ as in Claim~\ref{club}. For $\xi\in C$, $Q_\xi$
witnesses in $H(\chi)$ the existence of a countable $Q\prec H(\theta)$
with
\[
 P_\xi\prec Q,\qquad P_\xi\cap\omega_2=Q\cap\omega_2,\qquad
 P_\xi\cap\omega_3\subsetneq Q\cap\omega_3.
\]
All parameters of this assertion belong to $M$. By elementarity take
such a witness $P_\xi^*\in M$. Both $P_\xi$ and $P_\xi^*$ belong to
$Y$ since countable subsets of $H(\theta)$ belong to $H(\theta)$.

Choose a continuous strictly increasing sequence
$\langle\xi_i:i<\omega_1\rangle$ in $C$ with
$P_{\xi_i},P_{\xi_i}^*\in P_{\xi_{i+1}}$. This is possible since the
$P_\xi$ exhaust $Y$ and $C$ is closed and unbounded. By countability
$P_{\xi_i}^*\subseteq P_{\xi_{i+1}}$, so $P_{\xi_i}^*\prec P_{\xi_{i+1}}$.
Taking $M_i=P_{\xi_i}$ and $M_i^*=P_{\xi_i}^*$ gives the required
sequence, with $x,\omega_2\in M_0$.
\end{proof}

\begin{remark}
Similarly one can show $\mathrm{EFP}_{\omega_1}$ holds in $\mathrm{ZFC}$. However, the strength of $\mathrm{EFP}_{\kappa}$ comes from the fact that $\sup_{i\in \omega_1} M_i\cap \kappa <\kappa$. When $\mathrm{cf}(\kappa)>\omega_1$, this is automatic. When $\kappa=\omega_1$, imposing this additional requirement strengthens $\mathrm{EFP}_{\omega_1}$ to the usual Chang's conjecture as $M=\bigcup_{i<\omega_1} M_i$ is a structure whose intersection with $\omega_2$ is of size $\aleph_1$ while $M\cap \omega_1$ is countable.
\end{remark}

\section*{AI disclosure}
The main idea is due to ChatGPT 6.3 Astra. The author wrote and
simplified the original proofs. ChatGPT assisted with checking and
revising them.


\begin{thebibliography}{9}
\bibitem{Tod}
S.~Todor\v{c}evi\'c, Remarks on Martin's axiom and the continuum
hypothesis, \emph{Canad. J. Math.} \textbf{43} (1991), 832--851.

\bibitem{TodWalks}
S.~Todor\v{c}evi\'c,
\emph{Walks on Ordinals and Their Characteristics},
Progress in Mathematics, vol.~263,
Birkh\"auser, Basel, 2007.
\end{thebibliography}
\end{document}